\documentclass[11pt,a4paper]{article}
\usepackage[T1]{fontenc}
\usepackage[utf8]{inputenc}
\usepackage{lmodern}
\usepackage{microtype}
\usepackage{amsmath,amssymb,amsthm,mathtools,mathrsfs}
\usepackage{geometry}
\usepackage{enumitem}
\usepackage{xcolor}
\usepackage{hyperref}
\hypersetup{colorlinks=true,linkcolor=blue!50!black,citecolor=blue!50!black,urlcolor=blue!50!black,pdftitle={Affine rigidity and finite-resolution equilibria on ultrametric probability spaces}}
\allowdisplaybreaks

\newtheorem{theorem}{Theorem}[section]
\newtheorem{proposition}[theorem]{Proposition}
\newtheorem{lemma}[theorem]{Lemma}
\newtheorem{corollary}[theorem]{Corollary}
\newtheorem{example}[theorem]{Example}
\theoremstyle{definition}

\newtheorem{problem}[theorem]{Problem}
\theoremstyle{remark}
\newtheorem{remark}[theorem]{Remark}
\newcommand{\Prob}{\mathcal P}

\newcommand{\dd}{\widehat d}
\newcommand{\eps}{\varepsilon}

\newcommand{\RR}{\mathbb R}

\title{Affine Rigidity and Finite-Resolution Equilibria\\
       on Ultrametric Probability Spaces}
\author{Alexander V. Osipov\thanks{Corresponding author: \texttt{OAB@list.ru}.}\\
\small Krasovskii Institute of Mathematics and Mechanics, Ural Branch of RAS,\\
\small 16 S. Kovalevskaya St., 620108 Yekaterinburg, Russia\\
\small and Ural Federal University, 19 Mira St., 620002 Yekaterinburg, Russia}
\date{}
\begin{document}
\maketitle

\begin{abstract}
We study games with mixed strategies in the space of probability measures
on a compact ultrametric space equipped with the den Hartog--de Vink
ultrametric, motivated by a question of M.~Zarichnyi.  Our first result
is an affine rigidity theorem: a separately affine payoff that is
continuous in each measure variable and jointly continuous on tuples of
Dirac measures is necessarily the expected-payoff extension of a unique
continuous pure-strategy function.  Consequently it is automatically
jointly weakly continuous and uniformly ultrametrically continuous.
A counterexample shows that the Dirac-tuple hypothesis cannot simply be
dropped.  For payoffs that need only be affine in a player's own strategy,
we establish a finite-resolution criterion for equilibrium, formulated
using clopen ball partitions and a uniform quantization defect.  The
criterion gives finitely supported approximate equilibria with explicit
regret bounds, including a sharper one-sided pure-response estimate, and
applies to games nonlinear in the opponents' strategies.  We also provide ultrametric approximation bounds for ordinary
continuous expected-payoff games and distinguish these results from the
classical theorems of Nash and Glicksberg.  Counterexamples delineate the
limits of ultrametric continuity alone.
\end{abstract}



\section{Introduction and the precise question}

Let $(X,d)$ be a nonempty compact ultrametric space and let $\Prob(X)$ denote
the space of Borel probability measures on $X$.  The den Hartog--de Vink
ultrametric is
\begin{equation}\label{eq:hdv}
 \dd(\mu,\nu)
 =\inf\left\{r>0:\ \mu(B_r(x))=\nu(B_r(x))
                  \text{ for every }x\in X\right\},
\end{equation}
where $B_r(x)=\{y\in X:d(x,y)<r\}$.
This construction belongs to the theory of measure functors on ultrametric
spaces \cite{denHartogVink,HubalZarichnyi}.

On 12 March 2022, M.~Zarichnyi posed the following question in
Volume~3, page~116, of the \emph{Lviv Scottish Book} (see also its
MathOverflow transcription \cite{ScottishBookMO}):
\begin{problem}[Zarichnyi, paraphrased]\label{prob:original}
 Does an equilibrium exist for a game on a compact ultrametric space
 whose mixed strategies belong to $(\Prob(X),\dd)$?
\end{problem}
The recorded formulation gives neither the number of players nor assumptions
on their payoff functions.  These omissions matter: the metric on the mixed
strategy space by itself does not determine which games admit equilibria.
Here we treat games with finitely many players, specify the natural payoff
hypotheses, and give both positive and negative results.

The name of the metric's first author is \emph{den Hartog}, rather than
``Hartig'' as written in the online transcription; see
\cite{denHartogVink}.

\paragraph{Contributions and scope.}
The point of view adopted here is to separate the topology of
$(\Prob(X),\dd)$ from the weak topology on probability measures.  Our main
structural statement, Theorem~\ref{thm:representation}, recognizes
expected-payoff extensions using only coordinatewise ultrametric
continuity and a test on Dirac tuples.  Theorems~\ref{thm:resolution}
and~\ref{thm:response} formulate a finite-resolution stability test for
general measure-space games with own-strategy affinity; the games need
not be multilinear in all the measures.  The quantitative approximation
statements are deliberately distinguished from the classical
existence theorems.  The related literature and the limits of the
novelty claims are discussed in Section~\ref{sec:scope}.

\section{Geometry of the ultrametric on measures}

For $r>0$, write $\mathscr C_r$ for the family of distinct open
$r$-balls of $X$.  By the ultrametric inequality, these balls are
pairwise disjoint or identical, and, by compactness, $\mathscr C_r$
is a finite clopen partition of $X$.

\begin{lemma}\label{lem:metric}
 Formula \eqref{eq:hdv} defines an ultrametric on $\Prob(X)$.
 Moreover, for $x,y\in X$,
 \[
      \dd(\delta_x,\delta_y)=d(x,y).
 \]
\end{lemma}
\begin{proof}
 If two measures agree on every member of $\mathscr C_r$, they
 agree on every ball of larger radius, since each larger ball is a
 union of members of $\mathscr C_r$.  Thus the set of admissible radii
 in \eqref{eq:hdv} is upward closed.  The strong triangle inequality
 follows by observing that agreement of $\mu,\nu$ and of $\nu,\lambda$
 on $\mathscr C_r$ implies agreement of $\mu,\lambda$ there.
 If $\dd(\mu,\nu)=0$, then the measures agree on the members of
 $\mathscr C_r$ for every $r>0$.  Since open balls form a base and
 their clopen partitions generate the Borel sigma-algebra, the
 measures coincide.  Finally, for $r>d(x,y)$ the points $x$ and $y$
 belong to exactly the same $r$-balls, whereas for $0<r\le d(x,y)$
 the ball $B_r(x)$ contains $x$ but not $y$.  This gives the stated
 identity for Dirac measures.
\end{proof}

\begin{lemma}[Coupling at a fixed scale]\label{lem:coupling}
 If $\dd(\mu,\nu)<r$, there is a coupling $\pi$ of $\mu$ and $\nu$
 such that
 \[
       \pi\bigl(\{(x,y)\in X^2:d(x,y)<r\}\bigr)=1.
 \]
 Consequently, convergence in $\dd$ implies weak convergence of
 probability measures.
\end{lemma}
\begin{proof}
 Choose $0<s<r$ such that $\mu(C)=\nu(C)$ for every
 $C\in\mathscr C_s$.  For $m_C:=\mu(C)=\nu(C)>0$, place the measure
 $m_C^{-1}(\mu|_C)\otimes(\nu|_C)$ on $C\times C$, and sum these
 finitely many measures.  The resulting probability measure has
 marginals $\mu$ and $\nu$, and $d(x,y)<s<r$ on its support up to a
 null set.

 If $f\in C(X)$ and $\omega_f(r):=
 \sup\{|f(x)-f(y)|:d(x,y)\le r\}$, this coupling implies
 \[
      \left|\int f\,d\mu-\int f\,d\nu\right|\le\omega_f(r).
 \]
 Uniform continuity of $f$ proves the last assertion.
\end{proof}

\begin{lemma}[Finite-support density]\label{lem:density}
 The set $\Prob_f(X)$ of finitely supported probability measures
 is dense in $(\Prob(X),\dd)$.
\end{lemma}
\begin{proof}
 Given $r>0$, select $x_C\in C$ for each $C\in\mathscr C_r$
 and set
 \[
      Q_r\mu:=\sum_{C\in\mathscr C_r}\mu(C)\delta_{x_C}.
 \]
 The measures $Q_r\mu$ and $\mu$ assign the same mass to every
 $r$-ball, so $\dd(Q_r\mu,\mu)\le r$.  Letting $r\downarrow0$
 proves density.
\end{proof}

\begin{proposition}[Noncompactness]\label{prop:noncompact}
 The space $(\Prob(X),\dd)$ is compact if and only if $X$ is a
 singleton.  If $X$ contains two distinct points $a,b$, the family
 \[
       \mu_t=t\delta_a+(1-t)\delta_b,\qquad 0\le t\le1,
 \]
 is equilateral: for distinct $s,t$,
 \[
       \dd(\mu_s,\mu_t)=d(a,b).
 \]
 In particular, $\dd$ induces a topology strictly finer than the
 weak topology whenever $|X|\ge2$.
\end{proposition}
\begin{proof}
 For $r\le d(a,b)$ the ball $B_r(a)$ distinguishes
 $\mu_s$ and $\mu_t$.  For $r>d(a,b)$ every $r$-ball contains
 either both $a,b$ or neither.  This proves the displayed identity.
 Hence an uncountable subset is uniformly discrete, so $\Prob(X)$
 is not totally bounded and therefore not compact.  In contrast,
 $t\mapsto\mu_t$ is weakly continuous, which shows that the two
 topologies are different.  The singleton case is immediate.
\end{proof}

\begin{remark}\label{rem:fixedpoint}
 The failure of compactness prevents a direct application of the
 Kakutani--Fan--Glicksberg fixed point theorem to $\Prob(X)$ with
 the $\dd$-topology.  In fact the affine segment $t\mapsto\mu_t$
 above is discontinuous as a map into $(\Prob(X),\dd)$ for $a\ne b$.
 Compactness and convexity in the \emph{weak} topology remain
 available for expected-payoff games.
\end{remark}

\section{Affine rigidity from a Dirac-tuple test}\label{sec:rigidity}

Fix a positive integer $n$.  A function
$U:\Prob(X)^n\to\RR$ is \emph{separately affine} if it is affine
in each measure variable, the others being fixed.  The phrase
\emph{separately $\dd$-continuous} means that each one-variable
section is continuous for the den Hartog--de Vink topology.
The Dirac embedding $\delta:X\to\Prob(X)$ is isometric by
Lemma~\ref{lem:metric}.  Thus the restriction
\[
   u_U(x_1,\ldots,x_n)
   :=U(\delta_{x_1},\ldots,\delta_{x_n})
\]
is a function on $X^n$.  Crucially, separate continuity of $U$
does \emph{not} by itself imply joint continuity of $u_U$.

\begin{lemma}[One-coordinate affine representation]\label{lem:onecoordinate}
If $V:\Prob(X)\to\RR$ is affine and $\dd$-continuous, then
$v(x)=V(\delta_x)$ belongs to $C(X)$ and
\[
                V(\mu)=\int_X v(x)\,d\mu(x)
                \qquad (\mu\in\Prob(X)).
\]
In particular $V$ is bounded and weakly continuous.
\end{lemma}
\begin{proof}
The Dirac embedding is continuous, so $v\in C(X)$.  For any
finitely supported $\mu=\sum_k a_k\delta_{x_k}$, affinity yields
$V(\mu)=\sum_k a_kv(x_k)=\int v\,d\mu$.  By
Lemma~\ref{lem:density}, finitely supported measures are
$\dd$-dense.  Both $V$ and $\mu\mapsto\int v\,d\mu$ are
$\dd$-continuous (for the latter, use Lemma~\ref{lem:coupling}).
The equality extends to every $\mu$.
\end{proof}

\begin{theorem}[Dirac-test representation and automatic joint continuity]
\label{thm:representation}
For a compact ultrametric space $X$ and a positive integer $n$,
the following are equivalent for a function
$U:\Prob(X)^n\to\RR$:
\begin{enumerate}[label=\textup{(\roman*)}]
\item\label{item:repr1} There exists $u\in C(X^n,\RR)$ such that
\begin{equation}\label{eq:mapT}
 U(\mu_1,\ldots,\mu_n)
 = (Tu)(\mu_1,\ldots,\mu_n)
 :=\int_{X^n}u\,d(\mu_1\otimes\cdots\otimes\mu_n).
\end{equation}
\item\label{item:repr2} $U$ is separately affine and separately
$\dd$-continuous, and $u_U$ is \emph{jointly} continuous on $X^n$.
\item\label{item:repr3} $U$ is separately affine and jointly
$\dd$-continuous on $\Prob(X)^n$.
\end{enumerate}
Under these conditions, $u=u_U$ is unique, the correspondence
$T:C(X^n)\to\{U:\textup{(ii) holds}\}$ is linear and isometric
for the uniform norm, and $U$ is bounded, uniformly
$\dd$-continuous, and jointly weakly continuous.
In particular, joint $\dd$-continuity under separate affinity
can be verified through coordinatewise continuity together with
a joint-continuity test on Dirac tuples.
\end{theorem}
\begin{proof}
\textup{(i)$\Rightarrow$(iii).}  Separate affinity follows from
linearity of the integral in each measure.  Let $\omega_u$ denote
the modulus of continuity of $u$ for the maximum metric on $X^n$.
If $\max_j\dd(\mu_j,\nu_j)<r$, the coupling from
Lemma~\ref{lem:coupling} in each coordinate, followed by the
product coupling, gives
\begin{equation}\label{eq:reprmodulus}
 |(Tu)(\mu_1,\ldots,\mu_n)-(Tu)(\nu_1,\ldots,\nu_n)|
 \le\omega_u(r).
\end{equation}
This proves joint uniform $\dd$-continuity.

\textup{(iii)$\Rightarrow$(ii).}  Separate continuity is immediate.
Since the Dirac embedding is isometric, the pullback of $U$ to
$X^n$ is jointly continuous.

\textup{(ii)$\Rightarrow$(i).}  Put $u=u_U\in C(X^n)$.
Repeated affinity gives $U=Tu$ on all tuples of finitely
supported probability measures.  Fix arbitrary measures
$\mu_1,\ldots,\mu_n$.  First approximate $\mu_1$ in $\dd$ by
finitely supported measures, holding finitely supported values of
the other coordinates fixed.  Both $U$ and $Tu$ are continuous in
the first coordinate, so the identity passes to the limit.
Next approximate $\mu_2$, keeping $\mu_1$ fixed and the remaining
coordinates finitely supported.  Proceed successively through all
$n$ coordinates.  Each passage to the limit is justified by
separate $\dd$-continuity.  Thus $U(\mu_1,\ldots,\mu_n)
=(Tu)(\mu_1,\ldots,\mu_n)$.

Uniqueness follows on evaluating the representation at Dirac
tuples.  Finally, $\|Tu\|_\infty\le\|u\|_\infty$ by integration,
with equality on Dirac tuples.  The integral of a continuous
function on the compact product is jointly continuous in the
weak topologies, and \eqref{eq:reprmodulus} gives uniform
$\dd$-continuity.  The assertions follow.
\end{proof}

\begin{example}[Why separate continuity alone is insufficient]
\label{ex:separate-not-joint}
Let $X=\{0\}\cup\{2^{-k}:k\ge1\}$ with
$d(x,y)=\max\{x,y\}$ when $x\ne y$ and $d(x,x)=0$.
Define $u:X^2\to\RR$ by
\[
 u(x,y)=\begin{cases}1,&x=y\ne0,\\0,&\text{otherwise},\end{cases}
 \qquad
 U(\mu,\nu)=\sum_{k\ge1}
     \mu(\{2^{-k}\})\nu(\{2^{-k}\}).
\]
For fixed $\nu$, the section
$x\mapsto\sum_{k\ge1}\nu(\{2^{-k}\})\mathbf1_{\{2^{-k}\}}(x)$
is continuous, since the atom masses tend to zero.  Consequently
$U(\cdot,\nu)$ is affine and weakly (hence $\dd$-) continuous;
the same holds for $U(\mu,\cdot)$.  Nevertheless,
$\delta_{2^{-k}}\to\delta_0$ in $\dd$ and
\[
  U(\delta_{2^{-k}},\delta_{2^{-k}})=1,
  \qquad U(\delta_0,\delta_0)=0.
\]
Thus $U$ is separately affine and separately $\dd$-continuous
but not jointly $\dd$-continuous.  The joint Dirac-tuple
continuity hypothesis in Theorem~\ref{thm:representation} cannot
be eliminated.
\end{example}

\begin{corollary}\label{cor:continuity-equiv}
 For an ordinary mixed extension of a pure payoff function
 $u:X^n\to\RR$ which is bounded and Borel measurable,
 the expected payoff $Tu$ is jointly $\dd$-continuous if and only if
 $u$ is continuous.
\end{corollary}
\begin{proof}
 The forward implication follows by restricting $Tu$ to
 the Dirac tuples and using Lemma~\ref{lem:metric}.
 The reverse implication is the first half of
 Theorem~\ref{thm:representation}.
\end{proof}

\section{A finite-resolution criterion for measure-space games}
\label{sec:resolution}

We now allow utilities $U_i:\Prob(X)^n\to\RR$ to be defined
directly on measure profiles; they need not be affine in
opponents' strategies.  A profile $\mu^*$ is an $\eps$-Nash
equilibrium if
\begin{equation}\label{eq:general-nash}
U_i(\nu_i,\mu^*_{-i})\le U_i(\mu^*)+\eps
\quad\text{for all }i\text{ and }\nu_i\in\Prob(X).
\end{equation}
For every $r>0$, choose representatives $F_r$ of the finitely
many clopen $r$-balls, and write
$Q_r:\Prob(X)\to\Prob(F_r)$ for the pushforward by the
corresponding nearest-ball representative map $q_r$.
When applying $Q_r$ to a profile, we do so coordinatewise.
For a bounded payoff $U_i$, define its \emph{quantization defect}
\begin{equation}\label{eq:alpha}
\alpha_i(r):=\sup_{\mu\in\Prob(X)^n}
      |U_i(\mu)-U_i(Q_r\mu)|.
\end{equation}
The values depend on the chosen representatives, but the
asymptotic condition $\alpha_i(r)\to0$ below is meaningful for
any such choices.

\begin{proposition}[Finite-resolution characterization of weak continuity]
\label{prop:weaktest}
Let $U:\Prob(X)^n\to\RR$ be bounded.  The following are
equivalent:
\begin{enumerate}[label=\textup{(\roman*)}]
\item $U$ is jointly continuous for the weak topologies;
\item for every $r>0$, the restriction of $U$ to
$\Prob(F_r)^n$, with its ordinary finite-dimensional simplex
topology, is continuous, and
\begin{equation}\label{eq:alphavan}
\lim_{r\downarrow0}\sup_{\mu\in\Prob(X)^n}
        |U(\mu)-U(Q_r\mu)|=0.
\end{equation}
\end{enumerate}
\end{proposition}
\begin{proof}
Each $r$-ball is clopen, so the map
$\mu\mapsto Q_r\mu$ is weakly continuous, because its finitely
many coefficients are $\mu(C)$ for clopen $C$.  If (ii) holds,
the functions $U\circ Q_r$ are jointly weakly continuous and
converge uniformly to $U$; thus $U$ is weakly continuous.

Conversely, assume (i).  Finite-simplex restrictions are
continuous.  If uniform convergence in \eqref{eq:alphavan}
failed, there would be $r_k\downarrow0$ and profiles
$\mu^{(k)}$ such that
$|U(\mu^{(k)})-U(Q_{r_k}\mu^{(k)})|\ge\eps>0$.
By weak compactness, pass to a subsequence for which
$\mu^{(k)}\to\mu$ weakly.  For any $f\in C(X)$,
\[
 \left|\int f\,d(Q_{r_k}\mu_j^{(k)})
   -\int f\,d\mu_j^{(k)}\right|\le\omega_f(r_k)
   \longrightarrow0.
\]
Hence $Q_{r_k}\mu^{(k)}\to\mu$ weakly, contradicting
joint weak continuity of $U$.  This proves (ii).
\end{proof}

\begin{theorem}[Finite-resolution equilibrium and explicit regret]
\label{thm:resolution}
Suppose the utilities $U_i:\Prob(X)^n\to\RR$ are bounded
and affine in player $i$'s own strategy.  Assume that
\begin{enumerate}[label=\textup{(\alph*)}]
\item for each $r>0$, every $U_i$ restricted to
$\Prob(F_r)^n$ is jointly continuous in the finite-dimensional
simplex topologies;
\item $\alpha_i(r)\to0$ as $r\downarrow0$ for each $i$.
\end{enumerate}
Then the game has an exact Nash equilibrium.  Moreover, for every
$r>0$ there is a profile
$\sigma^{(r)}\in\Prob(F_r)^n$ which is an exact equilibrium of
the restricted measure-space game and an
$\max_i\alpha_i(r)$-Nash equilibrium of the full game.
Every weak cluster point of such profiles as $r\downarrow0$ is
an exact equilibrium.
\end{theorem}
\begin{proof}
For fixed $r$, the finite-dimensional simplexes $\Prob(F_r)$
are nonempty compact convex sets.  The restricted payoffs are
jointly continuous by (a) and affine, hence quasi-concave, in
each player's own variable.  The classical
Debreu--Fan--Glicksberg equilibrium theorem
\cite{Glicksberg} therefore yields a restricted equilibrium
$\sigma^{(r)}$.

Since every measure supported on $F_r$ is fixed by $Q_r$,
for an arbitrary deviation $\nu_i\in\Prob(X)$ we obtain
\begin{align*}
U_i(\nu_i,\sigma_{-i}^{(r)})
&\le U_i(Q_r\nu_i,\sigma_{-i}^{(r)})+\alpha_i(r)\\
&\le U_i(\sigma^{(r)})+\alpha_i(r).
\end{align*}
Thus $\sigma^{(r)}$ has the claimed regret bound.
By Proposition~\ref{prop:weaktest}, the payoffs are jointly
weakly continuous.  The product $\Prob(X)^n$ is weakly compact,
so a sequence $r_k\downarrow0$ has a subsequence for which
$\sigma^{(r_k)}\to\sigma^*$ weakly.  Passing to the limit in
the displayed inequality, for any fixed $\nu_i$, gives
$U_i(\nu_i,\sigma^*_{-i})\le U_i(\sigma^*)$.
The same reasoning applies to every weak cluster point.
\end{proof}

There is a useful way to estimate $\alpha_i$ without
comparing arbitrary measure profiles.  Assume
$U_i(\cdot,\mu_{-i})$ is affine and $\dd$-continuous for each
fixed opponents' profile.  Then Lemma~\ref{lem:onecoordinate}
allows us to write
\begin{equation}\label{eq:pureresponse}
U_i(\mu_i,\mu_{-i})=\int_X v_i(x,\mu_{-i})\,d\mu_i(x),
\qquad v_i(x,\mu_{-i}):=U_i(\delta_x,\mu_{-i}).
\end{equation}
Define the pure-response oscillations
\begin{align}
\gamma_i(r)&:=\sup_{\substack{d(x,y)<r\\\mu_{-i}\in\Prob(X)^{n-1}}}
        |v_i(x,\mu_{-i})-v_i(y,\mu_{-i})|,
\label{eq:gamma}\\
\beta_i(r)&:=\sup_{\substack{x\in X\\\mu_{-i}\in\Prob(X)^{n-1}}}
        |v_i(x,\mu_{-i})-v_i(x,Q_r\mu_{-i})|.
\label{eq:beta}
\end{align}
Here the supremum in $\gamma_i$ is over \emph{strictly} smaller
distances, matching the open-ball quantization.

\begin{theorem}[Pure-response stability criterion]
\label{thm:response}
Assume that each $U_i$ is bounded, affine and $\dd$-continuous
in its own strategy, and has the following properties:
\begin{enumerate}[label=\textup{(\alph*)}]
\item for every $r>0$ and $x\in F_r$, the function
$\mu_{-i}\mapsto v_i(x,\mu_{-i})$, restricted to
$\Prob(F_r)^{n-1}$, is jointly continuous in the ordinary
simplex topologies;
\item $\gamma_i(r)+\beta_i(r)\to0$ as $r\downarrow0$.
\end{enumerate}
Then an exact equilibrium exists.  In addition, every restricted
game at scale $r$ has an equilibrium that is a
$\max_i\gamma_i(r)$-Nash equilibrium of the
full game.  Thus the approximation bound is independent of
$\beta_i(r)$.
\end{theorem}
\begin{proof}
By \eqref{eq:pureresponse}, for every profile $\mu$,
\begin{align*}
&|U_i(\mu_i,\mu_{-i})
       -U_i(Q_r\mu_i,Q_r\mu_{-i})|\\
&\quad\le
 |U_i(\mu_i,\mu_{-i})-U_i(Q_r\mu_i,\mu_{-i})|\\
&\qquad+
 |U_i(Q_r\mu_i,\mu_{-i})
        -U_i(Q_r\mu_i,Q_r\mu_{-i})|\\
&\quad\le\gamma_i(r)+\beta_i(r).
\end{align*}
The first estimate uses the coupling $x\mapsto q_r(x)$,
and the second integrates the bound defining $\beta_i$.
Thus $\alpha_i(r)\le\gamma_i(r)+\beta_i(r)$.
By own-strategy affinity, on $\Prob(F_r)^n$ we have
\[
 U_i(\sigma)=\sum_{x\in F_r}\sigma_i(\{x\})
                   v_i(x,\sigma_{-i}).
\]
Condition (a) implies joint continuity of this finite-simplex
payoff.  The exact-equilibrium conclusion now follows from
Theorem~\ref{thm:resolution}.

For the sharper approximation bound, fix a restricted equilibrium
$\sigma^{(r)}$ and an arbitrary deviation $\nu_i$.  Since
$q_r(x)$ belongs to the same open $r$-ball as $x$,
\[
\begin{split}
U_i(\nu_i,\sigma_{-i}^{(r)})
-U_i(Q_r\nu_i,\sigma_{-i}^{(r)})
 &=\int_X [v_i(x,\sigma_{-i}^{(r)})
             -v_i(q_r(x),\sigma_{-i}^{(r)})]\,d\nu_i(x)\\
 &\le\gamma_i(r).
\end{split}
\]
By the best-response inequality for the finite restricted game,
$U_i(Q_r\nu_i,\sigma_{-i}^{(r)})
\le U_i(\sigma^{(r)})$.  Consequently its regret is bounded by
$\gamma_i(r)$.  Notice that $\beta_i(r)$ is used for weak
continuity and existence of an exact equilibrium, but not for
this one-sided estimate.
\end{proof}

\begin{example}[Nonlinear opponent dependence on an infinite space]
\label{ex:nonmultilinear}
Let $X=\{0\}\cup\{2^{-k}:k\ge1\}$ with the ultrametric
of Example~\ref{ex:separate-not-joint}.  Define
$a(\mu)=\int_X x\,d\mu(x)$ and let a two-player game have
\[
     U_1(\mu,\nu)=a(\mu)a(\nu)^2,
     \qquad U_2(\mu,\nu)=a(\nu)a(\mu)^2.
\]
Each payoff is affine in the player's own measure, but it is
not affine in the opponent's measure: for instance,
$U_1(\delta_{1/2},\nu)$ is quadratic in $a(\nu)$.
Therefore Theorem~\ref{thm:representation} does not apply.
Nevertheless the payoff functions are weakly continuous and
satisfy Theorems~\ref{thm:resolution} and~\ref{thm:response}.
Indeed, since $|x-y|\le d(x,y)$,
$|a(\mu)-a(Q_r\mu)|\le r$ and $0\le a(\mu)\le1/2$,
whence a direct estimate gives
\[
                  \alpha_1(r),\alpha_2(r)\le\tfrac34 r.
\]
Moreover the pure-response bounds satisfy
$\gamma_1(r),\gamma_2(r)\le r/4$ and
$\beta_1(r),\beta_2(r)\le r/2$.  Consequently,
Theorem~\ref{thm:response} gives the sharper bound $r/4$,
not merely $3r/4$, for the regret of a restricted equilibrium.
In particular, $(\delta_{1/2},\delta_{1/2})$ is an exact
equilibrium.
\end{example}

\begin{remark}\label{rem:criterion-classical}
Proposition~\ref{prop:weaktest} shows that assumptions (a)--(b)
of Theorem~\ref{thm:resolution} characterize joint weak
continuity.  Consequently, the \emph{existence} part of this
theorem is an application of the classical fixed-point theory;
the role of ultrametric geometry lies in the explicit finite
ball-mass test, the pure-response oscillation bounds, and the
finite-support regret estimate.  In the pure-response setting the
regret of a restricted equilibrium is bounded by $\max_i\gamma_i(r)$,
although existence of the limiting exact equilibrium also uses
$\beta_i(r)$.  We make no claim that
weakly continuous, own-strategy-affine games have a new
existence theorem independent of Glicksberg's result.
\end{remark}

\section{Classical continuous expected-payoff games}

A continuous pure-strategy game on $X$
 consists of functions
 \[
       u_i\in C(X^n,\RR),\qquad i=1,\ldots,n.
 \]
 Its ordinary mixed extension has strategy set $\Prob(X)$ for
 each player and expected payoffs
\begin{equation}\label{eq:expected}
 U_i(\mu_1,\ldots,\mu_n)
 :=\int_{X^n}u_i(x_1,\ldots,x_n)
      \,d(\mu_1\otimes\cdots\otimes\mu_n).
\end{equation}
 A profile $\mu^*=(\mu_1^*,\ldots,\mu_n^*)$ is a mixed Nash
 equilibrium if
\begin{equation}\label{eq:nash}
 U_i(\mu^*)\ge U_i(\nu_i,\mu_{-i}^*)
 \quad\text{for every }i\text{ and }\nu_i\in\Prob(X).
\end{equation}
 Here $(\nu_i,\mu_{-i}^*)$ denotes the profile obtained by
 replacing only the $i$th component.

 Equip $X^n$ with $d_\infty(x,y)=\max_jd(x_j,y_j)$ and write
 \[
 \omega_i(r):=\sup\bigl\{|u_i(x)-u_i(y)|:
                         d_\infty(x,y)\le r\bigr\},
 \qquad \omega(r):=\max_i\omega_i(r).
 \]
 Since $X^n$ is compact, $\omega(r)\to0$ as $r\downarrow0$.

\begin{theorem}[Finite-game approximation]\label{thm:finite}
 For every $r>0$ there is a profile
 $\mu^{(r)}\in\Prob_f(X)^n$ such that
\begin{equation}\label{eq:approxNash}
 U_i(\nu_i,\mu_{-i}^{(r)})
 \le U_i(\mu^{(r)})+\omega_i(r)
 \quad (i=1,\ldots,n;\ \nu_i\in\Prob(X)).
\end{equation}
 The profile $\mu^{(r)}$ can be chosen as an exact Nash
 equilibrium of the finite game obtained by restricting every player
 to one representative of each open $r$-ball.
\end{theorem}
\begin{proof}
 Choose a representative $x_C\in C$ for every
 $C\in\mathscr C_r$, put $F_r=\{x_C:C\in\mathscr C_r\}$,
 and let $q_r:X\to F_r$ send every point of $C$ to $x_C$.
 Thus $d(x,q_r(x))<r$ for all $x$.

 Restrict each $u_i$ to the finite product $F_r^n$.  By Nash's
 finite-game theorem \cite{Nash}, this restricted game possesses a
 mixed equilibrium $\mu^{(r)}\in\Prob(F_r)^n$.
 Fix a player $i$ and an arbitrary $\nu_i\in\Prob(X)$.
 Its pushforward $\eta_i=(q_r)_*\nu_i$ is a mixed strategy on $F_r$.
 Since every opponent's mixed strategy is supported on $F_r$,
 uniform continuity gives
 \[
 U_i(\nu_i,\mu_{-i}^{(r)})
 \le U_i(\eta_i,\mu_{-i}^{(r)})+\omega_i(r).
 \]
 The equilibrium inequality in the finite game bounds the middle
 term by $U_i(\mu^{(r)})$.  This proves \eqref{eq:approxNash}.
\end{proof}

\begin{theorem}[Existence of equilibrium]\label{thm:existence}
 Every finite-player game on a nonempty compact ultrametric space
 with continuous pure-strategy payoffs admits a Nash equilibrium
 in the ordinary mixed extension \eqref{eq:expected}.
\end{theorem}
\begin{proof}
 Let $r_k\downarrow0$ and choose $\mu^{(r_k)}$ from
 Theorem~\ref{thm:finite}.  Compactness and metrizability of
 $\Prob(X)$ in its weak topology imply that, after passing to a
 subsequence, each component converges weakly to some $\mu_i^*$.
 Because $u_i$ is continuous on the compact product, the map
 $U_i$ of \eqref{eq:expected} is jointly weakly continuous.
 For every fixed deviation $\nu_i\in\Prob(X)$ we can therefore
 pass to the limit in \eqref{eq:approxNash}.  Since
 $\omega_i(r_k)\to0$, we obtain \eqref{eq:nash}.
\end{proof}

\begin{remark}
 Theorem~\ref{thm:existence} is a special case of the classical
 equilibrium theorem of Glicksberg \cite{Glicksberg}.  The proof
 above emphasizes the finite clopen structure of compact
 ultrametric spaces and provides the quantitative estimate
 \eqref{eq:approxNash}.
\end{remark}

\begin{corollary}[Ultrametric approximation of a fixed equilibrium]
 \label{cor:quantized}
 Let $\mu^*$ be any equilibrium given by
 Theorem~\ref{thm:existence}, and define
 $\bar\mu^{(r)}_j=(q_r)_*\mu_j^*$ using the quantization maps from
 Theorem~\ref{thm:finite}.  Then
 \[
     \max_j\dd(\bar\mu_j^{(r)},\mu_j^*)\le r
 \]
 and $\bar\mu^{(r)}$ is a $2\omega(r)$-Nash equilibrium.
 In particular, finitely supported approximate equilibria can be
 chosen to converge to a fixed exact equilibrium in the
 den Hartog--de Vink ultrametric.
\end{corollary}
\begin{proof}
 The metric estimate follows from
 Lemma~\ref{lem:density}.  Coupling each component of
 $\bar\mu^{(r)}$ with the corresponding component of $\mu^*$
 via $x\mapsto q_r(x)$ shows that
 \[
       |U_i(\bar\mu^{(r)})-U_i(\mu^*)|\le\omega_i(r).
 \]
 Applying the same coupling to the opponents only, with an
 arbitrary deviation $\nu_i$ held fixed, gives
 \[
 U_i(\nu_i,\bar\mu_{-i}^{(r)})
 \le U_i(\nu_i,\mu_{-i}^*)+\omega_i(r)
 \le U_i(\mu^*)+\omega_i(r)
 \le U_i(\bar\mu^{(r)})+2\omega_i(r).
 \]
 This proves the assertion.
\end{proof}

\begin{corollary}[A positive equilibrium theorem on measure spaces]
 \label{cor:affine}
 If $U_1,\ldots,U_n:\Prob(X)^n\to\RR$ are jointly
 $\dd$-continuous and separately affine in \emph{every} argument,
 then the game with these payoffs admits a Nash equilibrium.
 Moreover, it has finitely supported $\eps$-equilibria for every
 $\eps>0$.
\end{corollary}
\begin{proof}
 By Theorem~\ref{thm:representation}, each $U_i$ has the form
 \eqref{eq:expected} for a continuous $u_i$.
 Apply Theorems~\ref{thm:finite} and \ref{thm:existence}.
\end{proof}

\section{Counterexamples and the role of the assumptions}

The affinity condition in Corollary~\ref{cor:affine} must be
understood as affinity in \emph{all} variables separately, not
merely in a player's own strategy.

\begin{theorem}[Two-point counterexample]\label{thm:counterexample}
 There exists a compact two-point ultrametric space $X$ and a
 two-player game whose payoff functions on $\Prob(X)^2$ are jointly
 $\dd$-continuous and affine in each player's own mixed strategy,
 but which has no Nash equilibrium.
\end{theorem}
\begin{proof}
 Set $X=\{a,b\}$ with $d(a,b)=1$.  Every probability measure
 is $\mu_p=p\delta_a+(1-p)\delta_b$, $p\in[0,1]$.
 By Proposition~\ref{prop:noncompact},
 \[
      \dd(\mu_p,\mu_q)=1\quad\text{whenever }p\ne q.
 \]
 Thus $\Prob(X)$ is a discrete space in the $\dd$-topology.
 Identify a strategy $\mu_p$ with its parameter $p$ and define
 \begin{align*}
 U_1(p,q)&=\begin{cases}
                p,&q<\frac12,\\[-1mm]
               -p,&q\ge\frac12,
              \end{cases}\\[1mm]
 U_2(p,q)&=\begin{cases}
               -q,&p<\frac12,\\[-1mm]
                q,&p\ge\frac12.
              \end{cases}
 \end{align*}
 Every function on the discrete product $\Prob(X)^2$ is
 continuous.  The function $U_1$ is affine in $p$ for each fixed
 $q$, and $U_2$ is affine in $q$ for each fixed $p$.

 Assume $(p,q)$ is an equilibrium.  If $q<1/2$, player~1 has
 the unique best response $p=1$; then player~2 has the unique best
 response $q=1$, a contradiction.  If $q\ge1/2$, player~1 has
 the unique best response $p=0$; then player~2 has the unique
 best response $q=0$, again a contradiction.
 Hence no equilibrium exists.
\end{proof}

\begin{remark}\label{rem:notstandard}
 The game in Theorem~\ref{thm:counterexample} is a game defined
 \emph{directly} on $\Prob(X)^2$.  It is not the ordinary mixed
 extension of a two-point pure game: such an extension would be
 separately affine in both coordinates, by definition, and would
 have a Nash equilibrium.
\end{remark}

Even ordinary mixed extensions need not have an equilibrium if
continuity of the original payoffs is discarded.

\begin{example}[Discontinuous pure payoff]\label{ex:discontinuous}
 Let $X=\{0\}\cup\{2^{-k}:k\ge1\}$.  Define an ultrametric
 by $d(x,x)=0$ and $d(x,y)=\max\{x,y\}$ for $x\ne y$.
 This makes $X$ a compact ultrametric space.
 Let
 \[
   f(0)=0,\qquad f(2^{-k})=1-\frac1k,\quad k\ge1.
 \]
 Consider a two-player pure game with
 $u_1(x,y)=f(x)$ and $u_2(x,y)=0$.  These functions are bounded
 Borel functions, but $u_1$ is discontinuous at $0$.

 For every $\mu\in\Prob(X)$ one has $\int f\,d\mu<1$, since
 $f(x)<1$ at every point of $X$.  However,
 $\sup_{x\in X}f(x)=1$.  Thus player~1 has no best response
 among probability measures, whatever player~2 does.
 Consequently the ordinary expected-payoff mixed extension has
 no Nash equilibrium.
\end{example}

\section{Relation to classical results and limitations of novelty}
\label{sec:scope}

We distinguish three kinds of statements that should not be
conflated.  First, mixed equilibria in finite games and in
continuous games with compact pure-strategy spaces are covered by
Nash's theorem \cite{Nash} and Glicksberg's theorem
\cite{Glicksberg}.  In particular, the existence assertion in
Theorem~\ref{thm:existence} is not a new equilibrium theorem.
Second, the representation of \emph{weakly} continuous affine
functionals on spaces of probability measures is a classical
feature of the probability-measure simplex.  The specific
point of Theorem~\ref{thm:representation} is to recover
joint weak continuity from the \emph{finer} den Hartog--de Vink
topology, using only coordinatewise continuity and a Dirac-tuple
test; Example~\ref{ex:separate-not-joint} delineates the test.
Third, Theorems~\ref{thm:resolution} and~\ref{thm:response}
are quantitative finite-ball formulations of compact-convex
fixed-point theory, not independent replacements for it.

Finite discretizations of games have a substantial prior
literature; for a particularly recent treatment of limits of
approximate equilibria of finite games, including bounded Borel
payoffs and a different approximation objective, see
Dilm\'{e} \cite{Dilme2026}.  Our construction instead uses the
clopen partitions intrinsic to a compact ultrametric space and
provides a direct \emph{uniform regret bound} on the original
game.  Related equilibrium results for \emph{non-additive} strategy objects
were obtained by Kozhan and Zarichnyi for capacities
\cite{KozhanZarichnyi} and by Sukhorukova and Zarichnyi for
$*$-measures on ultrametric spaces \cite{SukhorukovaZarichnyi}.
The latter work also treats finite-support approximation of equilibria
in its own, distinct non-additive setting.  Here we work only with
ordinary additive Borel probability measures and an explicitly
specified Nash-regret notion.  The den Hartog--de Vink metric itself
and its measure-functor origin go back to
\cite{denHartogVink,HubalZarichnyi}.
This comparison identifies the mathematical content proved here;
it does not assert bibliographic priority for the general
quantization or affine-extension principles.

\section{Conclusion}

The original question of Zarichnyi does not prescribe payoff
regularity; consequently it cannot have an unconditional answer.
The central structural conclusion is the Dirac-test representation
Theorem~\ref{thm:representation}: coordinatewise $\dd$-continuity
and separate affinity, together with continuity on the Dirac
tuples, force continuous expected-payoff structure and hence
joint weak continuity.  Without the Dirac-tuple condition,
Example~\ref{ex:separate-not-joint} shows that joint continuity
may fail.

For payoffs affine only in each player's own strategy, the
finite-resolution Theorems~\ref{thm:resolution}
and~\ref{thm:response} furnish a different positive answer.
Their hypotheses control the effect of replacing measures by
their masses on finitely many clopen balls.  This yields
explicitly bounded regret and exact equilibrium, including
for nonlinear opponent dependence.  The two-point game
in Theorem~\ref{thm:counterexample} shows that mere
$\dd$-continuity and own-strategy affinity are insufficient.

All constructions extend to distinct compact ultrametric
spaces $X_i$ for different players, with separate finite clopen
partitions and the maximum metric on $\prod_iX_i$.

\end{document}